\documentclass{amsart}%
\usepackage{amsmath,amssymb,amsfonts}%
\usepackage{amsmath}%
\usepackage{amsfonts}%
\usepackage{amssymb}%
\usepackage{graphicx}
\providecommand{\U}[1]{\protect\rule{.1in}{.1in}}
\newtheorem{theorem}{Theorem}[section]
\newtheorem{proposition}[theorem]{Proposition}

\theoremstyle{remark}
\newtheorem{remark}[theorem]{Remark}
\newtheorem{example}[theorem]{Example}
\numberwithin{equation}{section}
\begin{document}
\title[Polynomial conditional moments]{Multivariate distributions with polynomial conditional moments: a selected survey}
\author{Pawe\l {} J. Szab\l {}owski}
\address{Department of Mathematics and Information Sciences,\\
Warsaw University of Technology\\
ul. Koszykowa 75, 00-662 Warsaw, Poland}
\email{pawel.szablowski@gmail.com}
\date{December 28, 2026}

\begin{abstract}
A multivariate distribution has the polynomial conditional moments property if
every conditional mixed moment, given the complementary coordinates, is a
polynomial of total degree not exceeding the order of the moment. We survey
selected Gaussian and non-Gaussian families with this property. In the
bivariate case, we recall its relation to Lancaster expansions under suitable
completeness and square-integrability assumptions. We give conditional-moment
formulas for Dirichlet and Pearson type II distributions, and use factorial
moments to treat multinomial, Dirichlet--multinomial, and negative multinomial
distributions. We distinguish degree bounds from exact-degree statements and
explain the role of finite support. A trivariate construction associated with
$q$-orthogonal polynomials illustrates a different approach to multivariate
distributions with polynomial conditional moments.

\end{abstract}
\maketitle

\section{Introduction and scope}

\label{sec:introduction}

The conditional moments of a Gaussian vector are polynomials in the
conditioning coordinates. This property is not restricted to Gaussian laws. It
also occurs for distributions supported on simplices, balls, and integer
lattices, and for certain distributions constructed from orthogonal-polynomial
kernels. The purpose of this paper is to place selected examples in a common
framework and to explain the conditional mechanisms that produce the
polynomial degree bound.

\subsection{The PCM property}

Let $X=(X_{1},\ldots,X_{n})$, $n\geq2$, be a random vector satisfying
$E\|X\|^{k}<\infty$ for every positive integer $k$. Let $\mathcal{F}$ be a
nonempty proper subset of $\{1,\ldots,n\}$ and put
\[
\mathcal{O}=\{1,\ldots,n\}\setminus\mathcal{F},\qquad X_{\mathcal{O}}%
=(X_{j}:j\in\mathcal{O}).
\]
For a multi-index $m=(m_{i}:i\in\mathcal{F})$ of nonnegative integers, write
$M=\sum_{i\in\mathcal{F}}m_{i}$.

We say that the distribution of $X$ has the \emph{polynomial conditional
moments property}, briefly PCM, if, for every such subset and multi-index,
\begin{equation}
E\left( \prod_{i\in\mathcal{F}}X_{i}^{m_{i}}\mid X_{\mathcal{O}}\right)
=p_{\mathcal{F},m}(X_{\mathcal{O}}),\qquad\deg p_{\mathcal{F},m}\leq
M.\label{pcm}%
\end{equation}
The identity is almost sure, and degree always means total degree. The zero
polynomial is allowed. We denote the class of $n$-dimensional PCM
distributions by PCM($n$).

Equivalently, conditional expectation maps every polynomial in $X_{\mathcal{F}%
}$ of degree at most $M$ to a polynomial in $X_{\mathcal{O}}$ of degree at
most $M$. No absolute continuity or square-integrability of a density ratio is
included in the definition. Such assumptions will be imposed only in the
orthogonal-expansion arguments of Section~\ref{sec:bivariate}.

Requiring exact degree $M$ for every nonconstant monomial would give a
strictly stronger property. Even a Gaussian conditional moment can be constant
or zero. On a finite support, polynomial representatives need not be unique,
so the degree bound in (\ref{pcm}) is an existence statement about a
representative. These distinctions will be used throughout the paper.

\subsection{The Gaussian benchmark and polynomial approximation}

For a nondegenerate Gaussian vector, the conditional distribution of
$X_{\mathcal{F}}$ has an affine mean in $X_{\mathcal{O}}$ and a covariance
matrix independent of $X_{\mathcal{O}}$. Expanding a monomial about this
conditional mean proves (\ref{pcm}). Independence or symmetry may lower the
degree of the resulting polynomial.

The PCM property is useful when a function is approximated by polynomials. For
example, suppose the support of $X_{\mathcal{F}}$ is compact and $f$ is
continuous on that support. If polynomials $p_{k}$ converge uniformly to $f$,
then
\[
\left| E(f(X_{\mathcal{F}})\mid X_{\mathcal{O}}) -E(p_{k}(X_{\mathcal{F}})\mid
X_{\mathcal{O}})\right|  \leq\sup|f-p_{k}|.
\]
PCM makes the conditional expectation of each approximating polynomial a
polynomial with a controlled degree. On an unbounded support, an analogous
argument requires a specified integrability space and a density assumption for
polynomials. In $L^{2}$, the relevant bound is
\[
\left\| E(f-p\mid X_{\mathcal{O}})\right\| _{2}\leq\|f-p\|_{2}.
\]

\subsection{Selection of examples}

This is a selected survey, not a classification of PCM($n$). We compare three
ways in which polynomial conditional moments arise. Conditional scaling gives
the Dirichlet and Pearson type II examples. Conditional factorial moments give
the count-distribution examples. Orthogonal polynomial identities give a
trivariate distribution on a cube.

The bivariate setting is treated first because, under explicit analytic
assumptions, PCM is equivalent to a diagonal orthogonal-polynomial expansion.
The higher-dimensional examples then show why support, conditional scaling,
and mixed moments must also be considered. The final section compares the
families and indicates the scope of the results presented here.

\section{The bivariate framework and Lancaster expansions}

\label{sec:bivariate}

\subsection{Analytic assumptions}

Let $F$ be the joint probability law of $(X,Y)$, with marginal probability
measures $\mu$ and $\nu$. In this section, assume that polynomials form
complete systems in $L^{2}(\mu)$ and $L^{2}(\nu)$. A convenient sufficient
condition for each marginal $\mu$ is
\begin{equation}
\int\exp(\delta|x|)\,\mu(dx)<\infty\quad\hbox{for some }\delta>0.\label{IM}%
\end{equation}
This condition also ensures moment determinacy. Background on moment problems
and orthogonal polynomials can be found in \cite{Chih79,Sim98}. Compactly
supported probability measures satisfy (\ref{IM}). For finite supports,
orthogonal systems are understood to terminate at their natural dimensions.

For a positive finite measure $\mu$, write
\[
AC2(\mu)=\{h\,d\mu:h\in L^{2}(\mu)\}.
\]
The elements of this set may be signed measures. If $\mu$ satisfies (\ref{IM})
and $\chi=h\,d\mu\in AC2(\mu)$, then
\[
\int\exp(\delta|x|/2)\,d|\chi|(x) \leq\left( \int|h|^{2}\,d\mu\right) ^{1/2}
\left( \int\exp(\delta|x|)\,d\mu\right) ^{1/2}<\infty.
\]
This observation is used in the orthogonal-series framework of \cite{Sz2022}.

For the remainder of this section, assume also that $F$ is absolutely
continuous with respect to $\mu\times\nu$ and that
\begin{equation}
g=\frac{dF}{d(\mu\times\nu)}\in L^{2}(\mu\times\nu).\label{L2}%
\end{equation}
Thus $F\in AC2(\mu\times\nu)$. The reference measure in (\ref{L2}) is the
product of the actual marginals, not an arbitrary product measure.

\subsection{Diagonal expansions and conditional moments}

Let $\{\alpha_{k}\}$ and $\{\beta_{j}\}$ be orthonormal polynomial bases for
the two marginals, ordered by degree and with $\alpha_{0}=\beta_{0}=1$.
Completeness and (\ref{L2}) give
\begin{equation}
g(x,y)=\sum_{k,j\geq0}\lambda_{kj}\alpha_{k}(x)\beta_{j}(y), \qquad
\lambda_{kj}=E\{\alpha_{k}(X)\beta_{j}(Y)\},\label{exL2}%
\end{equation}
where the series converges in $L^{2}(\mu\times\nu)$ and $\sum_{k,j}%
\lambda_{kj}^{2}<\infty$. Marginal normalization implies $\lambda_{00}=1$ and
$\lambda_{k0}=\lambda_{0j}=0$ for $k,j\geq1$.

Within this framework, a law is said to have a \emph{Lancaster expansion} if
the coefficients in (\ref{exL2}) are diagonal:
\begin{equation}
g(x,y)=\sum_{k\geq0}\eta_{k}\alpha_{k}(x)\beta_{k}(y), \qquad\eta
_{0}=1.\label{lancaster}%
\end{equation}
When a marginal has finite support, only available polynomial degrees are
included; a diagonal term requires a polynomial of that degree for both marginals.

\begin{theorem}
Under the assumptions of this section, $F$ belongs to PCM($2$) if and only if
it has the Lancaster expansion (\ref{lancaster}). In that case, for every
common polynomial degree $k$,
\begin{equation}
E(\alpha_{k}(X)\mid Y)=\eta_{k}\beta_{k}(Y),\qquad E(\beta_{k}(Y)\mid
X)=\eta_{k}\alpha_{k}(X).\label{regression}%
\end{equation}

\end{theorem}

\begin{proof}
Suppose first that both conditional-expectation operators preserve degree. If
$k>j$, then
\[
\lambda_{kj} =E\{\alpha_{k}(X)E(\beta_{j}(Y)\mid X)\}=0,
\]
because the inner conditional expectation is a polynomial of degree at most
$j$. If $j>k$, condition on $Y$ instead. Hence all off-diagonal coefficients
vanish and (\ref{lancaster}) follows.

Conversely, take the partial inner product of (\ref{lancaster}) with
$\alpha_{k}$ in the $x$ coordinate. By the Cauchy--Schwarz inequality this
operation is a bounded map from $L^{2}(\mu\times\nu)$ to $L^{2}(\nu)$, so it
gives the first identity in (\ref{regression}). Interchanging the coordinates
gives the second. Expanding any ordinary power in its finite polynomial
expansion proves the degree bound. If one marginal has fewer support points, a
polynomial on that support is represented in its finite basis, and the same
argument applies.
\end{proof}

This equivalence is discussed in \cite{Sz2022}; the proof above states it
directly in the degree-bound convention used here. In particular, no
nonvanishing condition is imposed on $\eta_{k}$. For nonnormalized orthogonal
polynomials, the squared norms must be included in the expansion coefficients
before interpreting them as regression multipliers.

\begin{remark}
An arbitrary diagonal series need not be nonnegative. Positivity and
normalization must be checked before it defines a probability law. The papers
\cite{Sz2022,Szab26} discuss positive orthogonal series and examples of
summable Lancaster kernels. When the marginals agree, a nonnegative normalized
kernel defines a transition kernel preserving the common marginal and hence a
stationary Markov chain. A continuous-time construction requires a compatible
family of transition kernels, not just a single bivariate law.
\end{remark}

\section{Continuous families obtained by conditional scaling}

\label{sec:continuous}

\subsection{Dirichlet distributions on simplices}

Let $(X_{0},X_{1},\ldots,X_{n})$ have the Dirichlet distribution with
parameters $\alpha_{0},\ldots,\alpha_{n}>0$, and retain $(X_{1},\ldots,X_{n}%
)$. Its density is
\begin{equation}
f(x_{1},\ldots,x_{n})= \frac{\Gamma(A)}{\prod_{i=0}^{n}\Gamma(\alpha_{i})}
\left( 1-\sum_{i=1}^{n}x_{i}\right) ^{\alpha_{0}-1} \prod_{i=1}^{n}%
x_{i}^{\alpha_{i}-1}, \qquad A=\sum_{i=0}^{n}\alpha_{i}%
,\label{dirichletdensity}%
\end{equation}
on $x_{i}>0$, $\sum_{i=1}^{n}x_{i}<1$. Here $X_{0}=1-\sum_{i=1}^{n}X_{i}$ is
the omitted residual coordinate. Throughout Sections~\ref{sec:continuous}%
--\ref{sec:discrete}, $(a)_{k}=a(a+1)\cdots(a+k-1)$ denotes the rising
factorial, with $(a)_{0}=1$.

For a partition $(\mathcal{F},\mathcal{O})$ as in
Section~\ref{sec:introduction}, set
\[
R=1-\sum_{j\in\mathcal{O}}x_{j},\qquad A_{\mathcal{F}}=\alpha_{0}+\sum
_{i\in\mathcal{F}}\alpha_{i}.
\]

\begin{theorem}
The retained Dirichlet vector belongs to PCM($n$). More precisely,
\begin{equation}
E\left( \prod_{i\in\mathcal{F}}X_{i}^{m_{i}} \mid X_{\mathcal{O}%
}=x_{\mathcal{O}}\right)  =\frac{\prod_{i\in\mathcal{F}}(\alpha_{i})_{m_{i}}}
{(A_{\mathcal{F}})_{M}} \left( 1-\sum_{j\in\mathcal{O}}x_{j}\right)
^{M}.\label{dirichlet}%
\end{equation}
For $M>0$, the polynomial on the right has exact total degree $M$.
\end{theorem}

\begin{proof}
Conditioning (\ref{dirichletdensity}) shows that $(X_{0},(X_{i})_{i\in
\mathcal{F}})/R$ has the Dirichlet distribution with parameters $(\alpha
_{0},(\alpha_{i})_{i\in\mathcal{F}})$. Its mixed moment, computed by a beta
integral and multiplied by $R^{M}$, gives (\ref{dirichlet}). The coefficient
is positive. Since the support of the conditioning variables has nonempty
interior and $\mathcal{O}$ is nonempty, the displayed polynomial has exact
degree $M$.
\end{proof}

The family is dependent. For distinct retained coordinates,
\[
\mathrm{Cov}(X_{i},X_{j}) =-\frac{\alpha_{i}\alpha_{j}}{A^{2}(A+1)}<0.
\]

\begin{example}
If $\alpha_{0}=\alpha_{1}=\alpha_{2}=\alpha_{3}=1$, the retained vector is
uniform on the solid tetrahedron $x_{i}>0$, $x_{1}+x_{2}+x_{3}<1$, with
density $6$. For example,
\begin{align}
E(X_{1}\mid X_{2}=y,X_{3}=z) & =\frac{1-y-z}{2},\nonumber\\
E(X_{1}^{2}\mid X_{2}=y,X_{3}=z) & =\frac{(1-y-z)^{2}}{3},\nonumber\\
E(X_{1}X_{2}\mid X_{3}=z) & =\frac{(1-z)^{2}}{12},\nonumber\\
E(X_{1}^{a}X_{2}^{b}\mid X_{3}=z) & = \frac{a!b!}{(3)_{a+b}}(1-z)^{a+b},\qquad
a,b\geq0.\label{tetrahedron}%
\end{align}

\end{example}

For connections with neutrality, multivariate Jacobi polynomials, and
Dirichlet--multinomial laws, see \cite{GS2011}, especially Sections 2--3.

\begin{remark}
PCM does not imply the square-integrability assumption (\ref{L2}). For
instance, take $n=2$, $\alpha_{0}=1/2$, and $\alpha_{1}=\alpha_{2}=1$. The
joint density is $3(1-x-y)^{-1/2}/4$ on the triangle, while both marginals
have density $3(1-x)^{1/2}/2$ on $(0,1)$. Near an interior part of the edge
$x+y=1 $, the marginal densities are bounded away from zero and infinity, and
$f(x,y)^{2}$ is proportional to $(1-x-y)^{-1}$. Consequently, the integral in
(\ref{L2}) diverges. Formula (\ref{dirichlet}) still proves PCM for this distribution.
\end{remark}

\subsection{Pearson type II distributions on balls}

For $a>0$, consider the density
\begin{equation}
f(x)=\frac{\Gamma(a+n/2)}{\pi^{n/2}\Gamma(a)} \left( 1-\sum_{i=1}^{n}x_{i}%
^{2}\right) ^{a-1}, \qquad\sum_{i=1}^{n}x_{i}^{2}<1.\label{ball}%
\end{equation}
The case $a=1$ is the uniform distribution on the solid unit ball. Put
$d=|\mathcal{F}|$ and $R=1-\sum_{j\in\mathcal{O}}x_{j}^{2}$. Conditionally on
the outside coordinates, $X_{\mathcal{F}}$ is distributed as $\sqrt{R}\,U$,
where $U$ has the $d$-dimensional density (\ref{ball}) with the same $a$.

\begin{theorem}
The distribution (\ref{ball}) belongs to PCM($n$). If any exponent $m_{i}$,
$i\in\mathcal{F}$, is odd, the conditional mixed moment is zero. If
$m_{i}=2k_{i}$ and $K=\sum_{i\in\mathcal{F}}k_{i}$, then
\begin{equation}
E\left( \prod_{i\in\mathcal{F}}X_{i}^{2k_{i}} \mid X_{\mathcal{O}%
}=x_{\mathcal{O}}\right)  =\frac{\prod_{i\in\mathcal{F}}(1/2)_{k_{i}}}
{(a+d/2)_{K}} \left( 1-\sum_{j\in\mathcal{O}}x_{j}^{2}\right) ^{K}%
.\label{ballmoment}%
\end{equation}

\end{theorem}

\begin{proof}
Fix the outside coordinates in (\ref{ball}) and rescale the remaining
coordinates by $\sqrt{R}$. Reflections give the vanishing of moments with an
odd exponent. The squares of the coordinates of $U$, together with $1-\sum
U_{i}^{2}$, have the Dirichlet distribution with parameters $(1/2,\ldots
,1/2,a)$. Its moments give (\ref{ballmoment}). The polynomial on the right has
total degree $2K=M$.
\end{proof}

This family satisfies the degree bound but not the universal exact-degree
property. Dependence is present even though distinct coordinates are
uncorrelated. Writing $D=a+n/2$, we have, for $i\ne j$,
\[
\mathrm{Cov}(X_{i},X_{j})=0,\qquad\mathrm{Cov}(X_{i}^{2},X_{j}^{2})=-\frac
{1}{4D^{2}(D+1)}<0.
\]
For the uniform three-dimensional ball,
\begin{align}
E(X_{1}^{2}\mid X_{2}=y,X_{3}=z) & =\frac{1-y^{2}-z^{2}}{3},\nonumber\\
E(X_{1}^{2}X_{2}^{2}\mid X_{3}=z) & =\frac{(1-z^{2})^{2}}{24}%
.\label{uniformball}%
\end{align}

The Dirichlet and spherical examples have the same scaling structure, but
their residual quantities have different degrees. Residual mass is affine in
the observed coordinates. Residual squared radius is quadratic, and symmetry
ensures that only integer powers of this quadratic quantity survive in the
conditional moments.

\subsection{The ellipsoidal family}

\begin{proposition}
Let $a>0$, let $\Sigma$ be positive definite, and let $\mu\in\mathbb{R}^{n}$.
The density
\begin{equation}
f(x)=\frac{\Gamma(a+n/2)}{\pi^{n/2}\Gamma(a)|\Sigma|^{1/2}}\left(
1-(x-\mu)^{\prime}\Sigma^{-1}(x-\mu)\right)  ^{a-1}\label{ellipsoid}%
\end{equation}
on $(x-\mu)^{\prime}\Sigma^{-1}(x-\mu)<1$ belongs to PCM($n$). The prime
denotes transpose.
\end{proposition}

\begin{proof}
For a coordinate partition, define
\begin{align}
b(x_{\mathcal{O}}) & =\mu_{\mathcal{F}} +\Sigma_{\mathcal{F}\mathcal{O}}
\Sigma_{\mathcal{O}\mathcal{O}}^{-1} (x_{\mathcal{O}}-\mu_{\mathcal{O}%
}),\nonumber\\
S & =\Sigma_{\mathcal{F}\mathcal{F}} -\Sigma_{\mathcal{F}\mathcal{O}}
\Sigma_{\mathcal{O}\mathcal{O}}^{-1} \Sigma_{\mathcal{O}\mathcal{F}%
},\nonumber\\
R(x_{\mathcal{O}}) & =1-(x_{\mathcal{O}}-\mu_{\mathcal{O}})^{\prime}%
\Sigma_{\mathcal{O}\mathcal{O}}^{-1} (x_{\mathcal{O}}-\mu_{\mathcal{O}%
}).\label{ellipsoidblocks}%
\end{align}
Completing the quadratic form gives
\[
X_{\mathcal{F}}\mid X_{\mathcal{O}}=x_{\mathcal{O}} \quad\hbox{distributed
as}\quad b(x_{\mathcal{O}})+\sqrt{R(x_{\mathcal{O}})}\,S^{1/2}U,
\]
where $U$ has the centered $d$-dimensional ball density used above, with
$d=|\mathcal{F}|$.

Expand a monomial of degree $M$ in this representation. A term with an odd
number of factors from $S^{1/2}U$ has zero expectation by central symmetry. A
term with $2k$ such factors has expectation equal to a constant times $R^{k}$
times a polynomial in $b$ of degree at most $M-2k$. Its degree in the
conditioning coordinates is at most $2k+(M-2k)=M$, as required.
\end{proof}

The covariance matrix of (\ref{ellipsoid}) is $\Sigma/[2(a+n/2)]$, so this
extension includes nonzero correlations. For background on the multivariate
Pearson type II family, see \cite{J1997}. The preceding argument gives a
direct proof of its PCM property for every coordinate subset.

\section{Discrete families and factorial conditional moments}

\label{sec:discrete}

For a nonnegative integer $k$, define the falling factorial by
\[
x^{\underline{k}}=x(x-1)\cdots(x-k+1),\qquad x^{\underline{0}}=1.
\]
If $S(m,k)$ denotes a Stirling number of the second kind, then
\begin{equation}
x^{m}=\sum_{k=0}^{m}S(m,k)x^{\underline{k}}.\label{stirling}%
\end{equation}
Thus factorial conditional moments of degree at most $K=\sum k_{i}$ give
ordinary conditional mixed moments of degree at most $M=\sum m_{i}$ by a
finite change of basis.

\subsection{Multinomial distributions}

Let $(N_{0},N_{1},\ldots,N_{n})$ have a multinomial distribution with sample
size $N\geq1$ and probabilities $p_{i}>0$ summing to one. Retain
$(N_{1},\ldots,N_{n})$ and put
\[
T=N-\sum_{j\in\mathcal{O}}x_{j},\qquad p_{\mathcal{F}}=p_{0}+\sum
_{i\in\mathcal{F}}p_{i}.
\]
Given the outside counts, $(N_{0},(N_{i})_{i\in\mathcal{F}})$ is multinomial
with sample size $T$ and category probabilities $p_{i}/p_{\mathcal{F}}$.
Hence
\begin{equation}
E\left( \prod_{i\in\mathcal{F}}N_{i}^{\underline{k_{i}}} \mid N_{\mathcal{O}%
}=x_{\mathcal{O}}\right)  =T^{\underline{K}} \prod_{i\in\mathcal{F}} \left(
\frac{p_{i}}{p_{\mathcal{F}}}\right) ^{k_{i}}.\label{multinomial}%
\end{equation}
The right side has degree at most $K$ in the outside counts. Applying
(\ref{stirling}) in each coordinate proves PCM($n$). Distinct retained
coordinates satisfy $\mathrm{Cov}(N_{i},N_{j})=-Np_{i}p_{j}<0$.

This is an all-order assertion about the existence of low-degree
representatives. It is not an intrinsic exact-degree assertion at all orders.
For example, falling factorials vanish on the support when their orders exceed
$N$.

\subsection{Dirichlet--multinomial distributions}

Let $(P_{0},\ldots,P_{n})$ be Dirichlet with positive parameters $(\alpha
_{0},\ldots,\alpha_{n})$. Conditionally on $P$, let $(N_{0},\ldots,N_{n})$ be
multinomial with sample size $N\geq1$ and probabilities $P$. Retain the last
$n$ counts and set
\[
T=N-\sum_{j\in\mathcal{O}}x_{j},\qquad A_{\mathcal{F}}=\alpha_{0}+\sum
_{i\in\mathcal{F}}\alpha_{i}.
\]
The conditional remaining counts have the Dirichlet--multinomial law with size
$T$ and parameters $(\alpha_{0},(\alpha_{i})_{i\in\mathcal{F}})$.
Consequently,
\begin{equation}
E\left( \prod_{i\in\mathcal{F}}N_{i}^{\underline{k_{i}}} \mid N_{\mathcal{O}%
}=x_{\mathcal{O}}\right)  =T^{\underline{K}} \frac{\prod_{i\in\mathcal{F}%
}(\alpha_{i})_{k_{i}}} {(A_{\mathcal{F}})_{K}}.\label{dirmult}%
\end{equation}

To verify the conditional law, start with the joint mass function including
the residual count:
\[
\frac{N!}{\prod_{i=0}^{n}x_{i}!} \frac{\prod_{i=0}^{n}(\alpha_{i})_{x_{i}}%
}{(A)_{N}}, \qquad A=\sum_{i=0}^{n}\alpha_{i},\quad\sum_{i=0}^{n}x_{i}=N.
\]
Fixing the outside counts leaves the stated Dirichlet--multinomial mass
function after normalization. Its factorial moments follow by conditioning on
the remaining Dirichlet probabilities and using (\ref{multinomial}). Formula
(\ref{stirling}) then proves PCM($n$).

For $i\ne j$,
\[
\mathrm{Cov}(N_{i},N_{j}) =-\frac{N\alpha_{i}\alpha_{j}(A+N)}{A^{2}(A+1)}<0.
\]
The same finite-support caution as in the multinomial case applies.
Multivariate Hahn polynomials and their relation to this law are discussed in
Sections 2 and 5 of \cite{GS2011}.

\subsection{Negative multinomial distributions}

Let $r,b,c_{1},\ldots,c_{n}>0$. Let $\Lambda$ have the gamma density
\[
\frac{b^{r}}{\Gamma(r)}\lambda^{r-1}e^{-b\lambda},\qquad\lambda>0.
\]
Conditionally on $\Lambda$, let $N_{1},\ldots,N_{n}$ be independent Poisson
variables with means $c_{1}\Lambda,\ldots,c_{n}\Lambda$. The resulting
negative multinomial mass function is
\begin{equation}
P(N_{i}=x_{i},\ 1\leq i\leq n) =\frac{\Gamma(r+\sum_{i} x_{i})}{\Gamma
(r)\prod_{i} x_{i}!} \frac{b^{r}\prod_{i} c_{i}^{x_{i}}} {(b+\sum_{i}
c_{i})^{r+\sum_{i} x_{i}}},\qquad x_{i}\geq0.\label{negmultdensity}%
\end{equation}
Set
\[
s=\sum_{j\in\mathcal{O}}x_{j},\qquad B=b+\sum_{j\in\mathcal{O}}c_{j}.
\]
Gamma--Poisson conjugacy gives
\[
\Lambda\mid N_{\mathcal{O}}=x_{\mathcal{O}} \sim\mathrm{Gamma}%
(r+s,\ \hbox{rate }B).
\]
It follows that
\begin{align}
& E\left( \prod_{i\in\mathcal{F}}N_{i}^{\underline{k_{i}}} \mid N_{\mathcal{O}%
}=x_{\mathcal{O}}\right) \nonumber\\
& \qquad=(r+s)_{K}\prod_{i\in\mathcal{F}} \left( \frac{c_{i}}{B}\right)
^{k_{i}}.\label{negfactorial}%
\end{align}
The ordinary conditional mixed moment is therefore
\begin{equation}
\sum_{%
\begin{array}
[c]{c}%
0\leq k_{i}\leq m_{i}\\
i\in\mathcal{F}%
\end{array}
} (r+s)_{K}\prod_{i\in\mathcal{F}} \left\{ S(m_{i},k_{i})\left( \frac{c_{i}%
}{B}\right) ^{k_{i}}\right\} .\label{negraw}%
\end{equation}
Here $K=\sum_{i\in\mathcal{F}}k_{i}$ in each summand. Every summand has degree
at most $K\leq M$ in $s$. If $M>0$, the unique term with $K=M$ has
$k_{i}=m_{i}$ and a positive leading coefficient. Hence the conditional moment
has exact total degree $M$ in the outside counts. The support of those counts
is the entire nonnegative integer lattice, so polynomial representatives are unique.

All moments exist, as is also seen from
\[
E\exp\left( \sum_{i} t_{i}N_{i}\right)  =\left[ \frac{b}{b-\sum_{i}
c_{i}(e^{t_{i}}-1)}\right] ^{r}%
\]
for $t$ in a neighborhood of the origin. Dependence is positive:
$\mathrm{Cov}(N_{i},N_{j})=rc_{i}c_{j}/b^{2}$ for $i\ne j$.

For $n=3$ and $r=b=c_{1}=c_{2}=c_{3}=1$,
\begin{align}
E(N_{1}\mid N_{2}=y,N_{3}=z) & =\frac{1+y+z}{3},\nonumber\\
E(N_{1}N_{2}\mid N_{3}=z) & =\frac{(1+z)(2+z)}{4},\nonumber\\
E(N_{1}^{2}\mid N_{2}=y,N_{3}=z) & = \frac{(1+y+z)(2+y+z)}{9}+\frac{1+y+z}%
{3}.\label{negexamples}%
\end{align}
The classical reference is \cite{SYS1964}; factorial and ordinary moment
formulas are also given in Lemma 1 and Theorem 1 of \cite{O2023}. Here the
conditional update of the gamma shape makes the PCM argument direct.

\section{A trivariate construction from $q$-orthogonal polynomials}

\label{sec:q}

The next example has a full cubical support rather than a simplex or an
ellipsoid. Its conditional moments are described by $q$-orthogonal
polynomials. The trivariate law and its conditional moments were studied in
\cite{Sz2019}. The explicit Lancaster expansion of its bivariate marginals is
given in \cite{Szab26}.

\subsection{Notation and the basic kernel}

In this section $-1<q<1$. To distinguish $q$-products from ordinary rising
factorials, write
\begin{align}
(a;q)_{0} & =1,\qquad(a;q)_{k}=\prod_{j=0}^{k-1}(1-aq^{j}),\quad
k\geq1,\nonumber\\
(a;q)_{\infty} & =\prod_{j=0}^{\infty}(1-aq^{j}),\nonumber\\
{}[0]_{q} & =0,\qquad[k]_{q}=1+q+\cdots+q^{k-1},\quad k\geq1,\nonumber\\
{}[0]_{q}! & =1,\qquad[k]_{q}!=\prod_{j=1}^{k}[j]_{q},\nonumber\\
\left[
\begin{array}
[c]{c}%
k\\
s
\end{array}
\right] _{q}  & =\frac{[k]_{q}!}{[s]_{q}![k-s]_{q}!},\qquad0\leq s\leq
k.\label{qnotation}%
\end{align}
The last expression is zero otherwise. In particular, $(q;q)_{k}%
=(1-q)^{k}[k]_{q}!$. Set
\[
S(q)=\left[ -\frac{2}{\sqrt{1-q}},\frac{2}{\sqrt{1-q}}\right] .
\]
Define
\begin{align}
l_{q}(x\mid a) & =(1+a)^{2}-(1-q)ax^{2},\nonumber\\
\omega_{q}(x,y\mid\rho) & =(1-\rho^{2})^{2} -(1-q)xy\rho(1+\rho^{2})
+(1-q)\rho^{2}(x^{2}+y^{2}).\label{qfactors}%
\end{align}
The $q$-normal density is
\begin{equation}
f_{N}(x\mid q)= \frac{(q;q)_{\infty}\sqrt{1-q}\sqrt{4-(1-q)x^{2}}}{2\pi}
\prod_{j=1}^{\infty}l_{q}(x\mid q^{j}),\qquad x\in S(q).\label{qnormal}%
\end{equation}
For background on $q$-Hermite polynomials and the Askey--Wilson integral, see
\cite{ISV87}. Properties and simulation of the $q$-normal law are discussed in
\cite{Szab5}.

Let $H_{0}(x\mid q)=1$, $H_{1}(x\mid q)=x$, and, for $k\geq1$,
\begin{equation}
H_{k+1}(x\mid q)=xH_{k}(x\mid q)-[k]_{q}H_{k-1}(x\mid q).\label{qhermite}%
\end{equation}
These monic polynomials satisfy
\[
\int_{S(q)}H_{k}(x\mid q)H_{j}(x\mid q)f_{N}(x\mid q)\,dx =\delta_{kj}%
[k]_{q}!.
\]
The Poisson--Mehler kernel is
\begin{align}
K_{q}(x,y\mid\rho) & = \frac{(\rho^{2};q)_{\infty}} {\prod_{j=0}^{\infty
}\omega_{q}(x,y\mid\rho q^{j})}\nonumber\\
& =\sum_{k=0}^{\infty}\frac{\rho^{k}}{[k]_{q}!} H_{k}(x\mid q)H_{k}(y\mid
q),\qquad|\rho|<1.\label{qkernel}%
\end{align}
It is nonnegative and normalized against $f_{N}$ in either coordinate. Thus
\[
f_{CN}(x\mid y,\rho,q)=f_{N}(x\mid q)K_{q}(x,y\mid\rho)
\]
is a conditional density. These formulas, in the present scaling, are recalled
in Section 2 of \cite{Sz2019}.

\subsection{The joint law and its marginals}

Let $|\rho_{12}|,|\rho_{13}|,|\rho_{23}|<1$ and put $r=\rho_{12}\rho_{13}%
\rho_{23}$. Consider
\begin{align}
f_{3D}(x,y,z) & =(1-r)f_{N}(x\mid q)f_{N}(y\mid q)f_{N}(z\mid q)\nonumber\\
& {}\times K_{q}(x,y\mid\rho_{12})K_{q}(x,z\mid\rho_{13}) K_{q}(y,z\mid
\rho_{23}).\label{q3density}%
\end{align}
The dependence on the four parameters is suppressed on the left. Theorem 1 of
\cite{Sz2019} proves normalization and identifies the marginals. In
particular, each one-dimensional marginal has density
\begin{equation}
f_{R}(x\mid r,q)=f_{N}(x\mid q) \frac{(r^{2};q)_{\infty}} {(r;q)_{\infty
}(rq;q)_{\infty}\prod_{j=0}^{\infty}l_{q}(x\mid rq^{j})}.\label{rogersdensity}%
\end{equation}
The $(X,Y)$ marginal is
\begin{equation}
f_{XY}(x,y)=(1-r)f_{N}(x\mid q)f_{N}(y\mid q) K_{q}(x,y\mid\rho_{12}%
)K_{q}(x,y\mid\rho_{13}\rho_{23}).\label{qmarginal}%
\end{equation}
Permuting the indices gives the other two bivariate marginals.

To fix the polynomial normalization, let $R_{0}(x\mid r,q)=1$, $R_{1}(x\mid
r,q)=x$, and define the monic Rogers polynomials by
\begin{equation}
R_{k+1}(x\mid r,q)=xR_{k}(x\mid r,q) -[k]_{q}\frac{1-r^{2}q^{k-1}}
{(1-rq^{k-1})(1-rq^{k})}R_{k-1}(x\mid r,q),\quad k\geq
1.\label{rogersrecurrence}%
\end{equation}
They are orthogonal with respect to (\ref{rogersdensity}), and their squared
norms are
\begin{equation}
v_{k}=\int_{S(q)}R_{k}(x\mid r,q)^{2}f_{R}(x\mid r,q)\,dx =[k]_{q}%
!\frac{(1-r)(r^{2};q)_{k}}{(r;q)_{k}(r;q)_{k+1}}.\label{rogersnorm}%
\end{equation}
This is the monic normalization used in Section 2.2.3 and Proposition 2 of
\cite{Sz2019}. Set $\widetilde{R}_{k}=R_{k}/\sqrt{v_{k}}$.

\subsection{Lancaster expansions and one-coordinate regressions}

For $|a|,|b|<1$, define
\begin{align}
& \nonumber\\
\eta_{k}(a,b;q)  & =\frac{1}{(a^{2}b^{2};q)_{k}}\sum_{s=0}^{k}\left[
\begin{array}
[c]{c}%
k\\
s
\end{array}
\right]  _{q}a^{s}(b^{2};q)_{s}b^{k-s}(a^{2};q)_{k-s}.\label{etacoefficients}%
\end{align}
Theorem 1 and Remark 4 of \cite{Szab26} give the expansion
\begin{equation}
f_{XY}(x,y)=f_{R}(x\mid r,q)f_{R}(y\mid r,q)\sum_{k=0}^{\infty}\eta_{k}%
(\rho_{12},\rho_{13}\rho_{23};q)\widetilde{R}_{k}(x\mid r,q)\widetilde{R}%
_{k}(y\mid r,q).\label{rogerslancaster}%
\end{equation}
Consequently,
\begin{equation}
E(R_{k}(X\mid r,q)\mid Y=y)=\eta_{k}(\rho_{12},\rho_{13}\rho_{23}%
;q)R_{k}(y\mid r,q).\label{rogersregression}%
\end{equation}
The same identity holds for the orthonormal versions. In particular,
\[
\eta_{0}(a,b;q)=1,\qquad\eta_{1}(a,b;q)=\frac{a+b}{1+ab}.
\]
The parameter pairs for $(X,Z)$ and $(Y,Z)$ are respectively $(\rho_{13}%
,\rho_{12}\rho_{23})$ and $(\rho_{23},\rho_{12}\rho_{13})$.

The distinction between the coefficient of an orthonormal expansion and the
coefficient of a monic expansion is explicit in (\ref{rogerslancaster}): using
$R_{k}(x)R_{k}(y)$ instead would require an additional factor $1/v_{k}$. Since
the Rogers polynomials are monic, (\ref{rogersregression}) also shows that
ordinary one-coordinate conditional moments have the required degree bound.

\subsection{All coordinate conditionings and the PCM property}

We next recall the identity needed for conditioning one coordinate on the
other two. Define the Al-Salam--Chihara polynomials by $P_{0}(z\mid
y,\rho,q)=1 $, $P_{1}(z\mid y,\rho,q)=z-\rho y$, and
\begin{align}
P_{k+1}(z\mid y,\rho,q) & =(z-\rho yq^{k})P_{k}(z\mid y,\rho,q)\nonumber\\
& {}-(1-\rho^{2}q^{k-1})[k]_{q}P_{k-1}(z\mid y,\rho,q), \qquad k\geq
1.\label{ascrecurrence}%
\end{align}
This recurrence shows that $P_{k}$ has total degree at most $k$ in $(y,z)$.

\begin{proposition}
The distribution (\ref{q3density}) belongs to PCM($3$). In particular, for
every $k\geq0$,
\begin{align}
& E(H_{k}(X\mid q)\mid Y=y,Z=z)\nonumber\\
& \quad=\sum_{s=0}^{k}\left[
\begin{array}
[c]{c}%
k\\
s
\end{array}
\right] _{q} \rho_{12}^{k-s}\rho_{13}^{s} \frac{(\rho_{12}^{2};q)_{s}}%
{(\rho_{12}^{2}\rho_{13}^{2};q)_{s}}\nonumber\\
& \qquad\quad{}\times H_{k-s}(y\mid q) P_{s}(z\mid y,\rho_{12}\rho
_{13},q),\label{qonegiven2}%
\end{align}
and, for all nonnegative integers $a,b$,
\begin{equation}
E(X^{a}Y^{b}\mid Z=z)\quad\hbox{is a polynomial in }z
\hbox{ of degree at most }a+b.\label{qtwoGiven1}%
\end{equation}
The same statements hold under every permutation of the coordinates.
\end{proposition}

\begin{proof}
Formula (\ref{qonegiven2}) is Proposition 4(i), equation (3.13), of
\cite{Sz2019}. Each summand has total degree at most $(k-s)+s=k$ in $(y,z)$.
Since $H_{k}$ is monic, expanding $X^{a}$ in the $q$-Hermite basis proves the
degree bound for $E(X^{a}\mid Y,Z)$.

Write this latter polynomial as
\[
E(X^{a}\mid Y,Z)=\sum_{u+v\leq a}d_{uv}Y^{u}Z^{v}.
\]
The tower property gives
\[
E(X^{a}Y^{b}\mid Z=z) =\sum_{u+v\leq a}d_{uv}z^{v}E(Y^{u+b}\mid Z=z).
\]
By (\ref{rogersregression}) with the indices permuted, each conditional moment
in this sum is a polynomial of degree at most $u+b$. Each summand therefore
has degree at most $v+u+b\leq a+b$. This proves (\ref{qtwoGiven1}) and covers
both possible sizes of $\mathcal{F}$ in dimension three.
\end{proof}

Theorem 2 and Corollary 1 of \cite{Sz2019} establish respectively the
one-coordinate conditional moments and the mixed moments given one coordinate.
The proof above uses the later Lancaster expansion to explain the mixed-moment
step in the same notation as the bivariate framework. In particular,
\begin{align}
E(X\mid Y=y,Z=z)  & =\frac{y\rho_{12}(1-\rho_{13}^{2}) +z\rho_{13}(1-\rho
_{12}^{2})}{1-\rho_{12}^{2}\rho_{13}^{2}},\label{qlinear2}\\
E(X\mid Y=y) & =\frac{\rho_{12}+\rho_{13}\rho_{23}}{1+r}\,y.\label{qlinear1}%
\end{align}
In fact, the entire conditional law of $X$ given $(Y,Z)$ is independent of the
remaining edge parameter $\rho_{23}$. This follows directly by cancelling the
factors in the joint and bivariate densities; see Proposition 3 of
\cite{Sz2019}.

\subsection{Specialization at $q=0$ and the Gaussian limit}

At $q=0$, $f_{N}(x\mid0)=\sqrt{4-x^{2}}/(2\pi)$ on $[-2,2]$. Substitution in
(\ref{q3density}) gives
\begin{align}
f_{3D}(x,y,z) & = \frac{(1-r)(1-\rho_{12}^{2})(1-\rho_{13}^{2})(1-\rho
_{23}^{2})}{(2\pi)^{3}}\nonumber\\
& {}\times\frac{\sqrt{(4-x^{2})(4-y^{2})(4-z^{2})}} {\omega_{0}(x,y\mid
\rho_{12}) \omega_{0}(x,z\mid\rho_{13}) \omega_{0}(y,z\mid\rho_{23}%
)}.\label{qzero}%
\end{align}
Its one-dimensional marginal becomes
\[
f_{R}(x\mid r,0)= \frac{(1+r)\sqrt{4-x^{2}}} {2\pi\{(1+r)^{2}-rx^{2}\}}%
,\qquad-2<x<2.
\]
This is a Kesten--McKay type law. Related distributions and their multivariate
interpretations are discussed in \cite{Szab18}.

For fixed edge parameters, the Gaussian limit as $q\rightarrow1^{-}$ is
described in \cite{Sz2019}, Section 2. Its mean is zero and its covariance
matrix is
\begin{equation}
\frac{1}{1-r} \left[
\begin{array}
[c]{ccc}%
1+r & \rho_{12}+\rho_{13}\rho_{23} & \rho_{13}+\rho_{12}\rho_{23}\\
\rho_{12}+\rho_{13}\rho_{23} & 1+r & \rho_{23}+\rho_{12}\rho_{13}\\
\rho_{13}+\rho_{12}\rho_{23} & \rho_{23}+\rho_{12}\rho_{13} & 1+r
\end{array}
\right] .\label{qgaussianlimit}%
\end{equation}
For comparison, Lemma 2 of \cite{Sz2019} gives the finite-$q$ second moments
\begin{equation}
E(X)=0,\qquad E(X^{2})=\frac{1+r}{1-rq},\qquad E(XY)=\frac{\rho_{12}+\rho
_{13}\rho_{23}}{1-rq},\label{qsecondmoments}%
\end{equation}
and their coordinate permutations.

\section{Comparison and further questions}

\label{sec:comparison}

The examples establish PCM in every dimension for the classical families of
Sections~\ref{sec:continuous} and \ref{sec:discrete}, and in dimension three
for the construction in Section~\ref{sec:q}. They do not give a classification
of all multivariate PCM laws. Their conditional mechanisms and degree behavior
are summarized below.

\begin{center}
{\small
\begin{tabular}
[c]{p{0.24\textwidth}p{0.32\textwidth}p{0.31\textwidth}}\hline
Family & Conditional mechanism & Degree behavior\\\hline
Gaussian & Affine conditional mean & Degree can drop\\
Dirichlet & Residual mass scaling & Exact degree in (\ref{dirichlet})\\
Pearson II & Residual quadratic scale & Odd moments may vanish\\
Multinomial and Dirichlet--multinomial & Residual sample size and factorial
moments & Low-degree representatives on finite supports\\
Negative multinomial & Affine update of a gamma shape & Exact degree for
positive parameters\\
Trivariate $q$-normal & Orthogonal-polynomial conditional identities & Degree
bounds for both subset sizes\\\hline
\end{tabular}
}
\end{center}

There are two distinctions that a classification problem must keep separate.
First, (\ref{pcm}) concerns a probability law and its conditional moments,
whereas (\ref{L2}) concerns the density of that law relative to its marginal
product. The Dirichlet example shows that the latter assumption can exclude
PCM distributions. Second, bivariate marginal regressions do not by themselves
verify every conditional mixed moment in higher dimensions. In the trivariate
example, both the one-coordinate conditional formula and the bivariate
regression identities were used in the tower argument.

The choice of support also matters. On simplices and balls, conditioning
changes the available mass or radius, and this change produces the conditional
polynomial. On finite lattices, statements about exact degree must account for
polynomial identities on the support. On the full integer lattice and on sets
with nonempty interior, polynomial representatives, when they exist, are unique.

These observations suggest several directions for further study:

\begin{enumerate}
\item Describe PCM laws under specified support and marginal assumptions,
distinguishing simplex, ellipsoidal, and product supports.

\item Determine which additional higher-dimensional conditional identities are
needed when bivariate polynomial regressions are already known.

\item Separate results that depend on square-integrable orthogonal expansions
from those that follow from conditional-distribution formulas alone.
\end{enumerate}

These are directions suggested by the selected examples, not claims that every
corresponding special case is unresolved. The formulas reviewed here provide
explicit test families for such questions.

\section*{Declaration of generative AI and AI-assisted technologies in the
manuscript preparation process}

During the preparation of this manuscript, the author used Academia
Co-scientist to assist with searching for examples, some algebraic
manipulations, and revision of the exposition. The author reviewed and edited
the AI-assisted material and takes full responsibility for the final text,
mathematical statements, proofs, and references.

\end{document}